\documentclass[a4paper,11pt,twoside,final]{article}

\usepackage[left=30mm,right=30mm,top=30mm,bottom=30mm]{geometry}
\usepackage{cite,microtype}

\usepackage[utf8]{inputenc}
\usepackage{amsmath,amsfonts,amssymb}

\usepackage[osf,p]{newtxtext}

\newif\ifptmx\ptmxtrue
\ifptmx
  \let\keptboldmath\boldmath   
  \usepackage{mathptmx}
  \let\boldmath\keptboldmath   
  \SetSymbolFont{operators}{bold}{OT1}{txr}{bx}{n}
  \SetSymbolFont{letters}{bold}{OML}{txmi}{bx}{it}
  \SetSymbolFont{symbols}{bold}{OMS}{txsy}{bx}{n}
\else
  \usepackage[smallerops]{newtxmath}
\fi

\usepackage[cal=boondoxo]{mathalfa}

\usepackage{bm}

\usepackage{fancyhdr}
\makeatletter
\renewcommand\@makefntext[1]{\leftskip=0.0em\hskip-0.5em\@makefnmark#1}
\makeatother
\usepackage[colorlinks=true,allcolors=blue]{hyperref}
\hypersetup{pdftitle={Euler zigzag numbers in symmetry-reduced min-plus evaluation trees}, pdfauthor={Jos\'{e} Ricardo G. Mendon\c{c}a}, pdfkeywords={ranked tree shapes, increasing trees, and/or trees, Euler zigzag numbers, integer-valued polynomials}}

\usepackage{graphicx,booktabs,float}
\usepackage[small,bf]{caption}

\usepackage{amsthm}
\theoremstyle{plain}
\newtheorem{theorem}{Theorem}
\newtheorem{lemma}[theorem]{Lemma}
\newtheorem{proposition}[theorem]{Proposition}
\newtheorem{corollary}[theorem]{Corollary}

\theoremstyle{remark}
\newtheorem{remark}[theorem]{Remark}

\usepackage{etoolbox}
\AtEndEnvironment{remark}{\unskip\nobreak\hfill\ensuremath{\bigtriangleup}}

\newcommand{\mku}{\mkern1mu}
\renewcommand{\,}{\ifmmode\mkern2mu\else\thinspace\fi}
\renewcommand{\mid}{\ensuremath{\mkern2mu|\mkern2mu}}

\renewcommand{\leq}{\ensuremath{\leqslant}}
\renewcommand{\geq}{\ensuremath{\geqslant}}

\newcommand{\deq}{\mathrel{\mathop:}=}

\newcommand{\ind}{\text{\usefont{U}{bbold}{m}{n}1}}

\newcommand{\iid}{i.{\kern1pt}i.{\kern1pt}d.}
\newcommand{\ie}{i.{\kern1pt}e.}
\newcommand{\rhs}{r.{\kern1pt}h.{\kern1pt}s.}
\newcommand{\lhs}{l.{\kern1pt}h.{\kern1pt}s.}

\usepackage{tikz}
\usetikzlibrary{arrows.meta,backgrounds,fit}

\tikzset{
  minnode/.style={rectangle, draw=black, fill=white, text=black,
                  minimum size=5mm, inner sep=0pt, font=\scriptsize},
  plusnode/.style={circle, draw=black, fill=white, text=black,
                   minimum size=5.64mm, inner sep=0pt, font=\scriptsize},
  leafnode/.style={circle, draw=black, densely dashed, fill=white, text=black,
                   minimum size=5.64mm, inner sep=0pt, font=\scriptsize},
  treeedge/.style={draw=black, line cap=round},
  frommin/.style={shorten <=-1pt},
  tomin/.style={shorten >=-1pt}
}

\begin{document}

\pagestyle{empty}
\hypersetup{pageanchor=false}
\renewcommand{\thefootnote}{\fnsymbol{footnote}}

\begin{titlepage}

\begin{center}

{\Large \textbf{Euler zigzag numbers in symmetry-reduced min-plus evaluation trees}}

\vspace{4ex}

{\large \textbf{Jos\'{e} Ricardo G. Mendon\c{c}a}\footnote{Email: {\tt \href{mailto:jricardo@usp.br}{\nolinkurl{jricardo@usp.br}}} \hfill \today}} \\
\textit{Escola de Artes, Ci\^{e}ncias e Humanidades, Universidade de S\~{a}o Paulo \\ Avenida Arlindo Bettio, 1000, Vila Guaraciaba, 03828-000 S\~{a}o Paulo, SP, Brazil}

\vspace{4ex}

{\large\textbf{Abstract}}

\vspace{1ex}

\parbox{34em}
{A min-plus evaluation tree propagates unit leaf values towards the root, taking the minimum or sum at each internal vertex. On a complete rooted $q$-ary tree of depth $N$, we enumerate these operator assignments up to permutations of sibling subtrees, fixing the root value at $q^{N}-(q-1)j$. The normalized defect $j$ thus measures the distance from the all-sum maximum in units of the loss caused by a bottom-level minimum. For fixed $q \geq 2$ and $j \geq 1$, the number of symmetry classes agrees with an integer-valued polynomial in $N$ whenever $q^{N}>j$. Its degree is $j-1$ and its leading coefficient is $E_{j-1}/(j-1)!$, where $E_{n}$ is the $n$th Euler zigzag number. A multiset recurrence proves polynomiality. A decomposition into ranked binary skeletons with freely chosen branch levels explains why the leading coefficient is independent of the branching arity. For $q>j$, the enumeration coincides with a classical array of rooted trees with $j$ leaves at a common level. For $q \leq j$, at least the highest $q-1$ coefficients of the corresponding polynomials still agree. At $q=j$, exactly one additional class appears from depth two onwards.

\vspace{2ex}

{\noindent}\textbf{Keywords}: {ranked tree shapes}~$\cdot$ {increasing trees}~$\cdot$ {and/or trees}~$\cdot$ {Euler zigzag numbers}~$\cdot$ {integer-valued polynomials}

\vspace{1ex}

{\noindent}\textbf{2020 Mathematics Subject Classification}: Primary: 05A15; Secondary: 05A05, 05A16, 05C05, 11B68}

\end{center}

\end{titlepage}

\hypersetup{pageanchor=true}

\fancyhead[CE]{\small\textsc{J. R. G. Mendon\c{c}a}}
\fancyhead[CO]{\small\textsc{Euler zigzag numbers in symmetry-reduced min-plus evaluation trees}}
\fancyhead[LE,RO]{\small{\thepage}}
\pagestyle{fancy}


\section{Introduction}

\begin{figure}[htbp]
\centering
\begin{tikzpicture}[
  level distance=9mm,
  level 1/.style={sibling distance=72mm},
  level 2/.style={sibling distance=36mm},
  level 3/.style={sibling distance=18mm},
  edge from parent/.style={draw=none}]
\node[plusnode] (eval0) {$3$}
  child {node[minnode] (eval1) {$1$}
  child {node[minnode] (eval3) {$1$}
  child {node[leafnode] (eval7) {$1$}}
  child {node[leafnode] (eval8) {$1$}}}
  child {node[plusnode] (eval4) {$2$}
  child {node[leafnode] (eval9) {$1$}}
  child {node[leafnode] (eval10) {$1$}}}}
  child {node[plusnode] (eval2) {$2$}
  child {node[minnode] (eval5) {$1$}
  child {node[leafnode] (eval11) {$1$}}
  child {node[leafnode] (eval12) {$1$}}}
  child {node[minnode] (eval6) {$1$}
  child {node[leafnode] (eval13) {$1$}}
  child {node[leafnode] (eval14) {$1$}}}};
\begin{scope}[on background layer]
\draw[treeedge, tomin] (eval0) edge (eval1.north east);
\draw[treeedge] (eval0) edge (eval2);
\draw[treeedge, frommin, tomin] (eval1.south west) edge (eval3.north east);
\draw[treeedge, frommin] (eval1.south east) edge (eval4);
\draw[treeedge, tomin] (eval2) edge (eval5.north east);
\draw[treeedge, tomin] (eval2) edge (eval6.north west);
\draw[treeedge, frommin] (eval3.south west) edge (eval7);
\draw[treeedge, frommin] (eval3.south east) edge (eval8);
\draw[treeedge] (eval4) edge (eval9);
\draw[treeedge] (eval4) edge (eval10);
\draw[treeedge, frommin] (eval5.south west) edge (eval11);
\draw[treeedge, frommin] (eval5.south east) edge (eval12);
\draw[treeedge, frommin] (eval6.south west) edge (eval13);
\draw[treeedge, frommin] (eval6.south east) edge (eval14);
\end{scope}
\end{tikzpicture}
\caption{A realization of the min-plus binary tree $\mathcal{T}_{3}$. Squares are internal vertices labeled $\min$; circles are internal vertices labeled $+$; dashed circles are leaves, all equal to $1$. Vertex labels show the evaluated values; here the root vertex evaluates to $X_{3}=3$.}
\label{fig:minplus}
\end{figure}
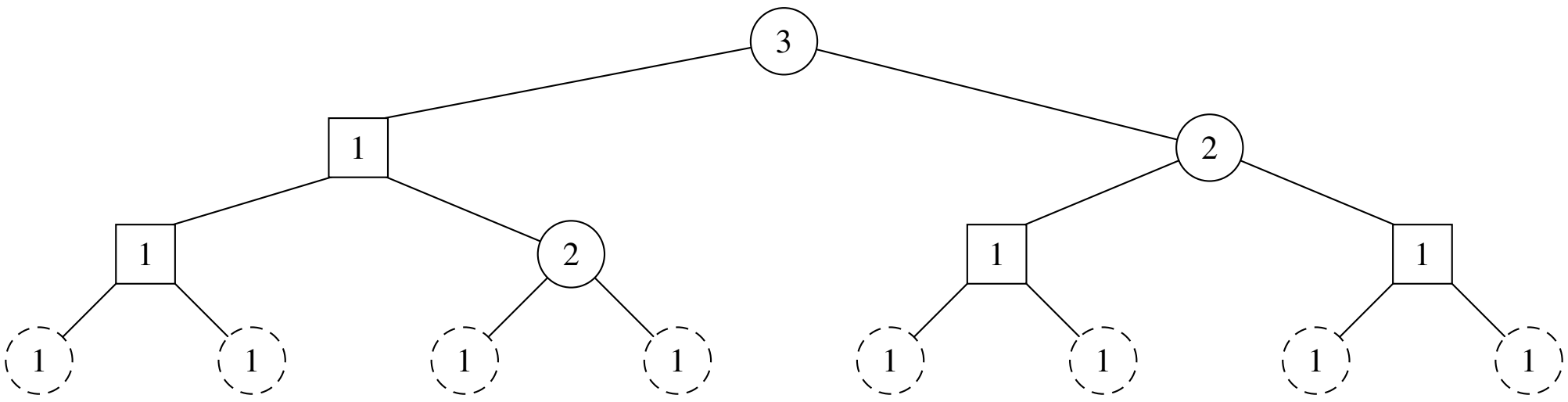

An operator-coloring of a rooted tree assigns an operation to each internal vertex. Given values at the leaves, evaluation towards the root associates a value with each coloring. In the min-plus binary tree, the internal operations are minimum and sum. Figure~\ref{fig:minplus} illustrates evaluation on a depth-three min-plus binary tree. Auffinger and Cable proved that $\log X_{N}/\pi\sqrt{N/3}$ converges in distribution to a $\operatorname{Beta}(2,1)$ law under independent, equally probable operator choices when all leaves of the tree are equal to $1$, the critical instance of the model \cite{AuffingerCable2017}. We recently examined the slow finite-depth convergence to this limit and derived an exact identity for the probability of a zero root value with Bernoulli $0$-$1$ leaves at criticality \cite{Mendonca2026a}. Here we turn to the combinatorics of min-plus evaluation trees: we count colorings with a prescribed root value, identifying those related by permutations of sibling subtrees. 

Passing from ordered lists of child classes to unordered multisets is a standard symmetry reduction for tree structures \cite{BergeronLabelleLeroux1998}. Fournier, Gardy, and Genitrini \cite{FournierGardyGenitrini2009} study random \textsc{and}/\textsc{or} formulas on complete binary trees, treating the two children of each internal vertex as an ordered pair. In the commutative binary model of Genitrini et al.~\cite{GenitriniEtAl2015}, the children are unordered and the leaves need not all lie at the same depth. We retain the complete tree of a fixed depth, quotient by child permutations but not by associativity, and refine the enumeration by the min-plus root value.

The root value has a simple Boolean interpretation. Label the leaves of a complete $q$-ary tree of depth $N$ with $q^{N}$ distinct Boolean variables and replace $+$ by $\wedge$ and $\min$ by $\vee$. In the resulting balanced read-once monotone formula, $X_{N}^{(q)}$ is the size of a smallest minterm, that is, the least number of variables that must be set to true to satisfy the formula. Indeed, this number is one at a leaf. At an \textsc{and} vertex we add the corresponding numbers for the child formulas, since their variable sets are disjoint. At an \textsc{or} vertex we take their minimum. Thus a smallest minterm omits $(q-1)j$ variables when the normalized defect is $j$.

For fixed positive defect $j$, the binary plane fiber contains at least $\binom{2^{N-1}}{j}$ colorings: choose $j$ bottom-level minima and color every other internal vertex plus. Its size grows exponentially in the depth, whereas the number of symmetry classes grows polynomially. Remark~\ref{rem:plane} gives the exact plane count and relates it to the orbit sizes.

Our enumeration parameter is the defect from the all-sum value. For binary trees, the number of classes with a fixed defect $j \geq 1$ is eventually a polynomial in the depth $N$, of degree $j-1$ and leading coefficient $E_{j-1}/(j-1)!$, where $E_{n}$ is the $n$th Euler zigzag number. These numbers enumerate alternating permutations with exponential generating function \cite{Stanley2010}
\begin{equation}
\label{eq:euler-zigzag}
\sec{z} + \tan{z} = \sum_{n \geq 0}E_{n}\frac{z^n}{n!}.
\end{equation}
The first Euler zigzag numbers are $1,\, 1,\, 1,\, 2,\, 5,\, 16,\, 61,\ldots$, OEIS sequence \href{https://oeis.org/A000111}{A000111} \cite{OEIS}.

Our main result extends this binary theorem to every fixed branching arity $q \geq 2$. A bottom-level minimum then loses $q-1$ units, so the appropriate defect is $(q^{N}-X_{N}^{(q)})/(q-1)$. With this normalization, both the degree and the Euler leading coefficient of the polynomial are independent of $q$. For $q>j$, the enumeration coincides with the equal-level rooted-tree array studied by Huberman and Hogg \cite{HubermanHogg1986}, now recorded as OEIS sequence \href{https://oeis.org/A290353}{A290353} \cite{OEIS}. For $q \leq j$, bounded branching and upper-level minima change the enumeration, but only in the coefficients of degree $j-q$ and below.

Section~\ref{sec:binary} treats the binary case as a warm-up. The recurrence for unordered pairs already yields the differential equation for the Euler coefficients. Section~\ref{sec:arity} shows why the same equation survives the passage to unordered multisets of $q$ child classes. In Section~\ref{sec:skeletons} we identify the classes of top order with ranked binary skeletons, which fit inside every $q$-ary tree and are enumerated by $E_{j-1}$ \cite{KuznetsovPakPostnikov1994,PalaciosEtAl2022}. Section~\ref{sec:classical-array} gives the array identification and the first min-plus correction. In Section~\ref{sec:examples} we prove the degree bound on the arity-dependent part of the polynomials and tabulate them for $j \leq 4$. Finally, in Section~\ref{sec:concluding} we compare the two routes to the Euler coefficient and pose some open questions.


\section{Binary trees and the Euler coefficients}
\label{sec:binary}

Let $\mathcal{T}_{N}$ be the complete rooted plane binary tree of depth $N$, with the root at level zero and all leaves at level $N$. It has $2^{N}-1$ internal vertices. Color each internal vertex by $\min$ or $+$, give every leaf value $1$, and evaluate upwards. Write $X_{N}(\sigma)$ for the root value of a coloring $\sigma$, and
\begin{equation}
\label{eq:binary-fibers}
\Omega_{N} \deq \{\min,+\}^{2^{N}-1}, \quad
\mathcal{C}_{N,v} \deq \{\sigma \in \Omega_{N}\colon X_{N}(\sigma)=v\}.
\end{equation}
There is one depth-zero coloring, consisting of a single leaf.
The plane fiber cardinalities $|\mathcal{C}_{N,v}|$, read row by row for $N \geq 1$ and $v=1,\ldots,2^N$, form OEIS sequence \href{https://oeis.org/A400584}{A400584} \cite{OEIS}.

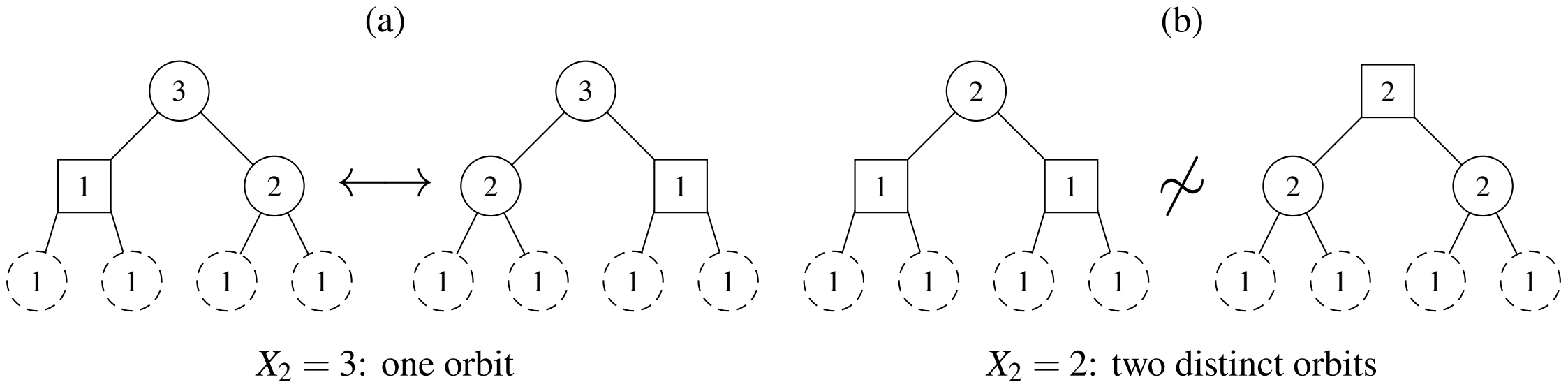
\begin{figure}[htbp]
\centering
\begin{tikzpicture}[
  level distance=9mm,
  level 1/.style={sibling distance=18mm},
  level 2/.style={sibling distance=9mm},
  edge from parent/.style={draw=none}]
\begin{scope}[shift={(-5.45,0)}]
\node[plusnode] (swapleft0) {$3$}
  child {node[minnode]  (swapleft1) {$1$}
  child {node[leafnode] (swapleft3) {$1$}}
  child {node[leafnode] (swapleft4) {$1$}}}
  child {node[plusnode] (swapleft2) {$2$}
  child {node[leafnode] (swapleft5) {$1$}}
  child {node[leafnode] (swapleft6) {$1$}}};
\begin{scope}[on background layer]
\draw[treeedge, tomin] (swapleft0) edge (swapleft1.north east);
\draw[treeedge] (swapleft0) edge (swapleft2);
\draw[treeedge, frommin] (swapleft1.south west) edge (swapleft3);
\draw[treeedge, frommin] (swapleft1.south east) edge (swapleft4);
\draw[treeedge] (swapleft2) edge (swapleft5);
\draw[treeedge] (swapleft2) edge (swapleft6);
\end{scope}
\end{scope}
\begin{scope}[shift={(-1.6,0)}]
\node[plusnode] (swapright0) {$3$}
  child {node[plusnode] (swapright1) {$2$}
  child {node[leafnode] (swapright3) {$1$}}
  child {node[leafnode] (swapright4) {$1$}}}
  child {node[minnode]  (swapright2) {$1$}
  child {node[leafnode] (swapright5) {$1$}}
  child {node[leafnode] (swapright6) {$1$}}};
\begin{scope}[on background layer]
\draw[treeedge] (swapright0) edge (swapright1);
\draw[treeedge, tomin] (swapright0) edge (swapright2.north west);
\draw[treeedge] (swapright1) edge (swapright3);
\draw[treeedge] (swapright1) edge (swapright4);
\draw[treeedge, frommin] (swapright2.south west) edge (swapright5);
\draw[treeedge, frommin] (swapright2.south east) edge (swapright6);
\end{scope}
\end{scope}
\begin{scope}[shift={(2.1,0)}]
\node[plusnode] (sameplus0) {$2$}
  child {node[minnode] (sameplus1) {$1$}
  child {node[leafnode] (sameplus3) {$1$}}
  child {node[leafnode] (sameplus4) {$1$}}}
  child {node[minnode] (sameplus2) {$1$}
  child {node[leafnode] (sameplus5) {$1$}}
  child {node[leafnode] (sameplus6) {$1$}}};
\begin{scope}[on background layer]
\draw[treeedge, tomin] (sameplus0) edge (sameplus1.north east);
\draw[treeedge, tomin] (sameplus0) edge (sameplus2.north west);
\draw[treeedge, frommin] (sameplus1.south west) edge (sameplus3);
\draw[treeedge, frommin] (sameplus1.south east) edge (sameplus4);
\draw[treeedge, frommin] (sameplus2.south west) edge (sameplus5);
\draw[treeedge, frommin] (sameplus2.south east) edge (sameplus6);
\end{scope}
\end{scope}
\begin{scope}[shift={(6.0,0)}]
\node[minnode] (samemin0) {$2$}
  child {node[plusnode] (samemin1) {$2$}
  child {node[leafnode] (samemin3) {$1$}}
  child {node[leafnode] (samemin4) {$1$}}}
  child {node[plusnode] (samemin2) {$2$}
  child {node[leafnode] (samemin5) {$1$}}
  child {node[leafnode] (samemin6) {$1$}}};
\begin{scope}[on background layer]
\draw[treeedge, frommin] (samemin0.south west) edge (samemin1);
\draw[treeedge, frommin] (samemin0.south east) edge (samemin2);
\draw[treeedge] (samemin1) edge (samemin3);
\draw[treeedge] (samemin1) edge (samemin4);
\draw[treeedge] (samemin2) edge (samemin5);
\draw[treeedge] (samemin2) edge (samemin6);
\end{scope}
\end{scope}
\node[font=\small] at (-3.5,0.65) {(a)};
\node[font=\Large] at (-3.5,-0.9) {$\longleftrightarrow$};
\node[font=\small] at (-3.5,-2.6) {$X_{2}=3$: one orbit};

\node[font=\small] at (4.05,0.65) {(b)};
\node[font=\LARGE] at (4.05,-0.9) {$\not\sim$};
\node[font=\small] at (4.05,-2.6) {$X_{2}=2$: two distinct orbits};
\end{tikzpicture}
\caption{The child-exchange quotient at depth two, with the vertex conventions of Figure~\ref{fig:minplus}. (a) Exchanging the root's children identifies the two plane colorings. (b) Both colorings have root value $2$, but one has a min root and the other a plus root, so they cannot be equivalent.}
\label{fig:orbit-quotient}
\end{figure}

Write $G_{N}$ for the automorphism group of the underlying rooted tree, with the plane order forgotten. Both operators are commutative, so $G_{N}$ acts on each value fiber. Define
\begin{equation}
\label{eq:binary-orbits}
A_{N}^{(2)}(j) \deq |\mathcal{C}_{N,2^{N}-j}/G_{N}|.
\end{equation}
Set $A_{N}^{(2)}(j)=0$ outside $0 \leq j \leq 2^{N}-1$. The all-plus coloring is the unique zero-defect class, so $A_{N}^{(2)}(0)=1$. The superscript records the branching arity. An orbit is determined recursively by its root color and an unordered pair of child orbits. Summing over the defect, the total number of classes $|\Omega_{N}/G_{N}|$ therefore equals $t(t+1)$ with $t=|\Omega_{N-1}/G_{N-1}|$, which from the single depth-zero coloring gives $1,\, 2,\, 6,\, 42,\, 1806, \ldots$, OEIS \href{https://oeis.org/A007018}{A007018} \cite{OEIS}. The orbits have unequal sizes, so their number is not the fiber cardinality divided by $|G_{N}|$. Figure~\ref{fig:orbit-quotient} distinguishes child-exchange equivalence from equality of evaluated values.

\begin{lemma}[Binary defect recurrence]
\label{lem:binary-recurrence}
For $1 \leq j<2^{N}$,
\begin{equation}
\label{eq:binary-difference}
A_{N+1}^{(2)}(j)-A_{N}^{(2)}(j) = 
\sum_{\substack{1 \leq a < b \\ a+b=j}} A_{N}^{(2)}(a){\mku}A_{N}^{(2)}(b) +\ind_{\{2 \mid j\}}\binom{A_{N}^{(2)}(j/2)+1}{2}.
\end{equation}
\end{lemma}

\begin{proof}
Since the target value $2^{N+1}-j$ exceeds the largest possible value $2^{N}$ of a minimum root, the root is plus-colored and the child defects sum to $j$. The pair $\{0,j\}$ contributes $A_{N}^{(2)}(j)$. Distinct positive defects contribute products of the corresponding class counts, while equal defects contribute unordered pairs with repetition, giving the binomial term. Subtracting the $\{0,j\}$ contribution yields (\ref{eq:binary-difference}).
\end{proof}

\begin{theorem}[Binary orbit polynomials]
\label{thm:binary}
For every fixed $j \geq 1$, there is an integer-valued polynomial $P_{j}^{(2)}$ of degree $j-1$ such that
\begin{equation}
\label{eq:binary-polynomial}
A_{N}^{(2)}(j) = P_{j}^{(2)}(N), \quad 2^{N}>j.
\end{equation}
Its leading coefficient is $E_{j-1}/(j-1)!$. In particular,
\begin{equation}
\label{eq:binary-asymptotic}
A_{N}^{(2)}(j) \sim \frac{E_{j-1}}{(j-1)!}N^{j-1}.
\end{equation}
\end{theorem}

\begin{proof}
Write $\lambda_{j}$ for the leading coefficient of $P_{j}^{(2)}$. There is one defect-one class at depth one. Applying (\ref{eq:binary-difference}) with $j=1$ shows that $A_{N}^{(2)}(1)=1$ for every $N \geq 1$. For $j=2$, the right-hand side is $\binom{1+1}{2}=1$. At depth two there are two defect-two classes: a min root with two plus children and a plus root with two min children. Thus $A_{N}^{(2)}(2)=N$ for $N \geq 2$.

Proceed by induction on $j \geq 3$, with the positivity of the leading coefficients $\lambda_{a}$, $a<j$, as part of the induction hypothesis. Let $M$ be the least depth with $2^{M}>j$. For $N \geq M$, Lemma~\ref{lem:binary-recurrence} applies, and all $A_{N}^{(2)}(a)$ with $1 \leq a < j$ in (\ref{eq:binary-difference}) agree with their polynomials because $a<j<2^{N}$. Each product with $a+b=j$ has degree $j-2$ and leading coefficient $\lambda_{a}\lambda_b>0$; the diagonal term, when present, has the same degree and leading coefficient $\lambda_{j/2}^{2}/2>0$. Positivity prevents cancellation, and the pair $\{1,j-1\}$ is always present. Thus the finite difference has degree exactly $j-2$; summing the finite differences with initial value $A_{M}^{(2)}(j)$ gives a polynomial $P_{j}^{(2)}$ of degree $j-1$ with positive leading coefficient, agreeing with $A_{N}^{(2)}(j)$ whenever $2^{N}>j$.

A polynomial of degree $j-1$ taking integer values at $j$ consecutive integers is integer-valued; apply this criterion to $P_{j}^{(2)}$ at $N = M,\, \ldots,\, M+j-1$.

We have $\lambda_{1} = \lambda_{2} = 1$. For even $j \geq 4$, the linear part of the diagonal binomial term has degree $j/2-1 < j-2$ and does not affect the leading coefficient. Comparing the degree-$(j-2)$ terms therefore gives
\begin{equation}
\label{eq:leading-recurrence}
(j-1)\lambda_{j} = \frac{1}{2}\sum_{a=1}^{j-1}\lambda_{a}{\mku}\lambda_{j-a}, 
\quad j \geq 3.
\end{equation}
The case $j=2$ is separate: its diagonal term is $1$, not the quadratic approximation $1/2$.

For the formal power series $\Lambda(z) \deq \sum_{j \geq 1}\lambda_{j}z^{j-1}$, (\ref{eq:leading-recurrence}) and the two initial coefficients give
\begin{equation}
\label{eq:euler-ode}
\Lambda'(z) = \frac{\Lambda(z)^{2}+1}{2}, \quad \Lambda(0)=1.
\end{equation}
Its unique formal solution is $\Lambda(z) = \sec{z}+\tan{z}$. Comparing with (\ref{eq:euler-zigzag}) proves the assertion.
\end{proof}


\section{Arbitrary branching arity}
\label{sec:arity}

Let $\mathcal{T}_{N}^{(q)}$ be the complete rooted plane $q$-ary tree of depth $N$, where $q \geq 2$. It has
\begin{equation}
m_{N}^{(q)} \deq \frac{q^{N}-1}{q-1}
\end{equation}
internal vertices. Each internal operation is either the minimum of all $q$ child values or their sum. Leaves still have value $1$. Define $\Omega_{N}^{(q)}$, $X_{N}^{(q)}$, and $\mathcal{C}_{N,v}^{(q)}$ as in (\ref{eq:binary-fibers}), with this tree and these $q$-ary operations. Write $G_{N}^{(q)}$ for the automorphism group of the underlying rooted tree, without its plane order. Equivalence now allows arbitrary permutations of the $q$ children independently at every internal vertex, while retaining every operator color.

Every attainable value is congruent to $1$ modulo $q-1$. Indeed, the assertion holds at the leaves; a minimum selects one child value, and a sum of $q$ child values congruent to $1$ is again congruent to $1$. The all-sum value is $q^{N}$. We therefore define
\begin{equation}
\label{eq:normalized-defect}
A_{N}^{(q)}(j) \deq \bigl|\mathcal{C}_{N,q^{N}-(q-1)j}^{(q)}/G_{N}^{(q)}\bigr|.
\end{equation}
Thus $j$ is the defect in units of $q-1$, the loss produced by replacing one bottom-level sum by a minimum. Set $A_{N}^{(q)}(j)=0$ when $j$ is outside $0 \leq j \leq m_{N}^{(q)}$. At depth zero, $A_0^{(q)}(0)=1$. The all-sum coloring is the unique coloring of maximal value, so $A_{N}^{(q)}(0)=1$. For $q=2$, this definition agrees with (\ref{eq:binary-orbits}).

\begin{lemma}[Multiset recurrence]
\label{lem:multiset}
For $1 \leq j < q^{N}$,
\begin{equation}
\label{eq:multiset-recurrence}
A_{N+1}^{(q)}(j) = \sum_{\substack{m_{1},\ldots,m_{j} \geq 0 \\ \sum_{1}^{j} a{\mku}m_{a}=j \\ \sum_{1}^{j}m_{a} \leq q}}\; \prod_{a=1}^{j}\binom{A_{N}^{(q)}(a)+m_{a}-1}{m_{a}}.
\end{equation}
A factor with $m_{a}=0$ is interpreted as $1$, including when $A_{N}^{(q)}(a)=0$; a factor with $m_{a}>0$ and $A_{N}^{(q)}(a)=0$ is zero.
\end{lemma}

\begin{proof}
Since $j<q^{N}$,
\begin{equation}
q^{N+1}-(q-1)j > q^{N},
\end{equation}
so the root cannot be a minimum. For a sum root the normalized defects add:
\begin{equation}
\sum_{\ell=1}^{q}\bigl(q^{N}-(q-1)j_{\ell}\bigr) = 
q^{N+1}-(q-1)\sum_{\ell=1}^{q}j_{\ell}.
\end{equation}
A root orbit is therefore an unordered multiset of $q$ child orbits with total defect $j$. If $m_{a}$ children have positive defect $a$, choosing their classes amounts to choosing a multiset of size $m_{a}$ from $A_{N}^{(q)}(a)$ classes, giving the corresponding binomial factor. The remaining children have the unique zero-defect class and contribute no further factor. Summing over the possible multiplicities proves (\ref{eq:multiset-recurrence}).
\end{proof}

\begin{theorem}[Arity-independent Euler leading coefficients]
\label{thm:arity}
For every fixed $q \geq 2$ and $j \geq 1$, there is an integer-valued polynomial $P_{j}^{(q)}$ of degree $j-1$ such that
\begin{equation}
\label{eq:arity-polynomial}
A_{N}^{(q)}(j) = P_{j}^{(q)}(N), \quad q^{N} > j.
\end{equation}
Its leading coefficient is independent of $q$ and equals $E_{j-1}/(j-1)!$. Consequently,
\begin{equation}
\label{eq:arity-asymptotic}
A_{N}^{(q)}(j) \sim \frac{E_{j-1}}{(j-1)!}N^{j-1}.
\end{equation}
\end{theorem}

\begin{proof}
At depth one the only positive-defect class has defect one, so $A_{1}^{(q)}(1)=1$. For $j=1$, (\ref{eq:multiset-recurrence}) has only the term $m_{1}=1$. Hence $A_{N}^{(q)}(1)=1$ for every $N \geq 1$.

For $j=2$ and $q^{N}>2$, the multiplicity patterns are $m_{2}=1$ and $m_{1}=2$. Both are available for every $q \geq 2$, and
\begin{equation}
\label{eq:arity-defect-two-difference}
A_{N+1}^{(q)}(2)-A_{N}^{(q)}(2) = \binom{A_{N}^{(q)}(1)+1}{2}=1.
\end{equation}
The initial values $A_{2}^{(2)}(2)=2$ and $A_{1}^{(q)}(2)=0$ for $q \geq 3$ give $P_{2}^{(2)}(N)=N$ and $P_{2}^{(q)}(N)=N-1$ for $q \geq 3$. Thus $P_{1}^{(q)}$ is constant and $P_{2}^{(q)}$ is linear, with leading coefficients one.

For $j \geq 3$, assume polynomiality and positive leading coefficients for all smaller positive defects, and let $M$ be the least depth with $q^{M}>j$. For $N \geq M$, Lemma~\ref{lem:multiset} applies and every $A_{N}^{(q)}(a)$, $a<j$, agrees with its polynomial, since $a<j<q^{N}$. Subtract the contribution $A_{N}^{(q)}(j)$ of the pattern $m_{j}=1$. Every remaining pattern uses only defects $a<j$ and has
\begin{equation}
r \deq \sum_{a=1}^{j}m_{a} \geq 2
\end{equation}
positive-defect children, so the corresponding summand has degree at most
\begin{equation}
\label{eq:pattern-degree}
\sum_{a=1}^{j}m_{a}(a-1) = \sum_{a=1}^{j}a{\mku}m_{a}-r = j-r.
\end{equation}
This follows because $\binom{P(N)+m-1}{m}$ is a polynomial in $P(N)$ of degree at most $m$.

By (\ref{eq:pattern-degree}), patterns with $r=2$ have degree at most $j-2$, and those with $r \geq 3$ have lower degree. The split $\{1,j-1\}$ exists at every arity and has degree exactly $j-2$ with positive leading coefficient. All other summands have nonnegative leading coefficients, so it cannot cancel. Summing the finite differences with initial value $A_{M}^{(q)}(j)$ gives (\ref{eq:arity-polynomial}), with degree $j-1$ and positive leading coefficient; integer-valuedness follows from the criterion in Theorem~\ref{thm:binary}.

Only the $r=2$ patterns contribute to the leading coefficient $\lambda_{j}^{(q)}$. Unequal defects $a<b$ give the product $\lambda_{a}^{(q)}\lambda_b^{(q)}$; for even $j \geq 4$, the equal-defect pattern gives $\frac{1}{2}(\lambda_{j/2}^{(q)})^{2}$. The part of the equal-defect binomial factor that is linear in $A_N^{(q)}(j/2)$ has lower degree. Therefore
\begin{equation}
\label{eq:arity-leading-recurrence}
(j-1)\lambda_{j}^{(q)} = \frac{1}{2}\sum_{a=1}^{j-1}
\lambda_{a}^{(q)}\lambda_{j-a}^{(q)}, \quad j \geq 3.
\end{equation}
Together with $\lambda_{1}^{(q)}=\lambda_{2}^{(q)}=1$, this is (\ref{eq:leading-recurrence}), irrespective of $q$. The formal differential equation (\ref{eq:euler-ode}) therefore gives $\lambda_{j}^{(q)}=E_{j-1}/(j-1)!$.
\end{proof}

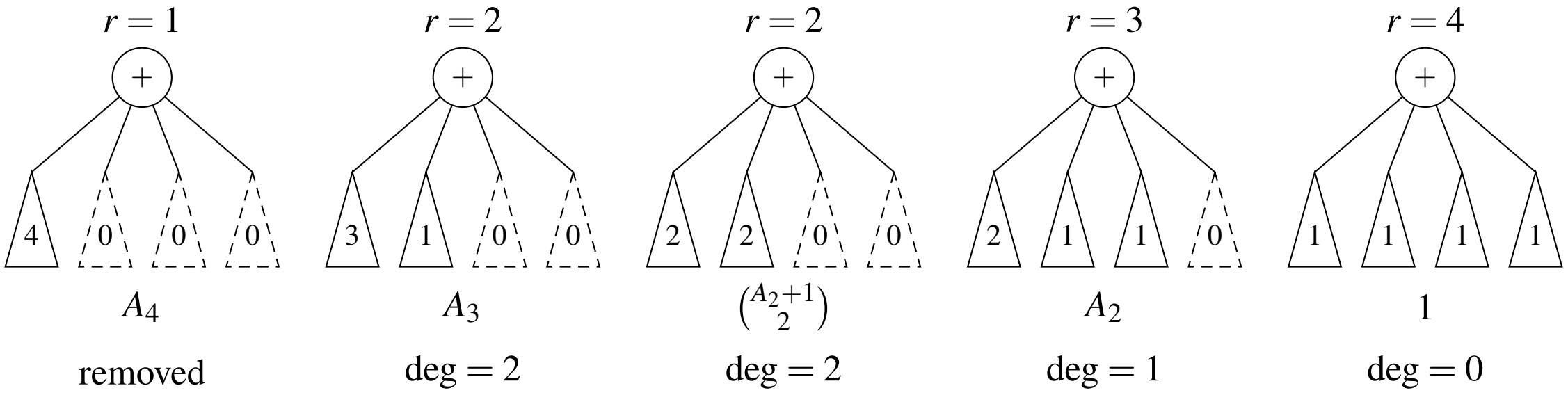
\begin{figure}[tbp]
\centering
\begin{tikzpicture}
\begin{scope}[shift={(-6.1,0)}]
\node[plusnode] (splitroot0) at (0,0) {$+$};
\coordinate (splitchild00) at (-1.05,-0.9);
\draw[draw=black] (splitchild00)--++(-0.25,-0.9)--++(0.5,0)--cycle;
\node[font=\scriptsize] at (-1.05,-1.5) {$4$};
\coordinate (splitchild01) at (-0.35,-0.9);
\draw[draw=black, densely dashed] (splitchild01)--++(-0.25,-0.9)--++(0.5,0)--cycle;
\node[font=\scriptsize] at (-0.35,-1.5) {$0$};
\coordinate (splitchild02) at (0.35,-0.9);
\draw[draw=black, densely dashed] (splitchild02)--++(-0.25,-0.9)--++(0.5,0)--cycle;
\node[font=\scriptsize] at (0.35,-1.5) {$0$};
\coordinate (splitchild03) at (1.05,-0.9);
\draw[draw=black, densely dashed] (splitchild03)--++(-0.25,-0.9)--++(0.5,0)--cycle;
\node[font=\scriptsize] at (1.05,-1.5) {$0$};
\begin{scope}[on background layer]
\draw[treeedge] (splitroot0)--(splitchild00);
\draw[treeedge] (splitroot0)--(splitchild01);
\draw[treeedge] (splitroot0)--(splitchild02);
\draw[treeedge] (splitroot0)--(splitchild03);
\end{scope}
\node[font=\small] at (0,0.55) {$r=1$};
\node[font=\small] at (0,-2.18) {$A_4$};
\node[font=\small] at (0,-2.8) {removed};
\end{scope}
\begin{scope}[shift={(-3.05,0)}]
\node[plusnode] (splitroot1) at (0,0) {$+$};
\coordinate (splitchild10) at (-1.05,-0.9);
\draw[draw=black] (splitchild10)--++(-0.25,-0.9)--++(0.5,0)--cycle;
\node[font=\scriptsize] at (-1.05,-1.5) {$3$};
\coordinate (splitchild11) at (-0.35,-0.9);
\draw[draw=black] (splitchild11)--++(-0.25,-0.9)--++(0.5,0)--cycle;
\node[font=\scriptsize] at (-0.35,-1.5) {$1$};
\coordinate (splitchild12) at (0.35,-0.9);
\draw[draw=black, densely dashed] (splitchild12)--++(-0.25,-0.9)--++(0.5,0)--cycle;
\node[font=\scriptsize] at (0.35,-1.5) {$0$};
\coordinate (splitchild13) at (1.05,-0.9);
\draw[draw=black, densely dashed] (splitchild13)--++(-0.25,-0.9)--++(0.5,0)--cycle;
\node[font=\scriptsize] at (1.05,-1.5) {$0$};
\begin{scope}[on background layer]
\draw[treeedge] (splitroot1)--(splitchild10);
\draw[treeedge] (splitroot1)--(splitchild11);
\draw[treeedge] (splitroot1)--(splitchild12);
\draw[treeedge] (splitroot1)--(splitchild13);
\end{scope}
\node[font=\small] at (0,0.55) {$r=2$};
\node[font=\small] at (0,-2.18) {$A_{3}$};
\node[font=\small] at (0,-2.8) {$\deg=2$};
\end{scope}
\begin{scope}[shift={(0,0)}]
\node[plusnode] (splitroot2) at (0,0) {$+$};
\coordinate (splitchild20) at (-1.05,-0.9);
\draw[draw=black] (splitchild20)--++(-0.25,-0.9)--++(0.5,0)--cycle;
\node[font=\scriptsize] at (-1.05,-1.5) {$2$};
\coordinate (splitchild21) at (-0.35,-0.9);
\draw[draw=black] (splitchild21)--++(-0.25,-0.9)--++(0.5,0)--cycle;
\node[font=\scriptsize] at (-0.35,-1.5) {$2$};
\coordinate (splitchild22) at (0.35,-0.9);
\draw[draw=black, densely dashed] (splitchild22)--++(-0.25,-0.9)--++(0.5,0)--cycle;
\node[font=\scriptsize] at (0.35,-1.5) {$0$};
\coordinate (splitchild23) at (1.05,-0.9);
\draw[draw=black, densely dashed] (splitchild23)--++(-0.25,-0.9)--++(0.5,0)--cycle;
\node[font=\scriptsize] at (1.05,-1.5) {$0$};
\begin{scope}[on background layer]
\draw[treeedge] (splitroot2)--(splitchild20);
\draw[treeedge] (splitroot2)--(splitchild21);
\draw[treeedge] (splitroot2)--(splitchild22);
\draw[treeedge] (splitroot2)--(splitchild23);
\end{scope}
\node[font=\small] at (0,0.55) {$r=2$};
\node[font=\small] at (0,-2.18) {$\binom{A_{2}+1}{2}$};
\node[font=\small] at (0,-2.8) {$\deg=2$};
\end{scope}
\begin{scope}[shift={(3.05,0)}]
\node[plusnode] (splitroot3) at (0,0) {$+$};
\coordinate (splitchild30) at (-1.05,-0.9);
\draw[draw=black] (splitchild30)--++(-0.25,-0.9)--++(0.5,0)--cycle;
\node[font=\scriptsize] at (-1.05,-1.5) {$2$};
\coordinate (splitchild31) at (-0.35,-0.9);
\draw[draw=black] (splitchild31)--++(-0.25,-0.9)--++(0.5,0)--cycle;
\node[font=\scriptsize] at (-0.35,-1.5) {$1$};
\coordinate (splitchild32) at (0.35,-0.9);
\draw[draw=black] (splitchild32)--++(-0.25,-0.9)--++(0.5,0)--cycle;
\node[font=\scriptsize] at (0.35,-1.5) {$1$};
\coordinate (splitchild33) at (1.05,-0.9);
\draw[draw=black, densely dashed] (splitchild33)--++(-0.25,-0.9)--++(0.5,0)--cycle;
\node[font=\scriptsize] at (1.05,-1.5) {$0$};
\begin{scope}[on background layer]
\draw[treeedge] (splitroot3)--(splitchild30);
\draw[treeedge] (splitroot3)--(splitchild31);
\draw[treeedge] (splitroot3)--(splitchild32);
\draw[treeedge] (splitroot3)--(splitchild33);
\end{scope}
\node[font=\small] at (0,0.55) {$r=3$};
\node[font=\small] at (0,-2.18) {$A_{2}$};
\node[font=\small] at (0,-2.8) {$\deg=1$};
\end{scope}
\begin{scope}[shift={(6.1,0)}]
\node[plusnode] (splitroot4) at (0,0) {$+$};
\coordinate (splitchild40) at (-1.05,-0.9);
\draw[draw=black] (splitchild40)--++(-0.25,-0.9)--++(0.5,0)--cycle;
\node[font=\scriptsize] at (-1.05,-1.5) {$1$};
\coordinate (splitchild41) at (-0.35,-0.9);
\draw[draw=black] (splitchild41)--++(-0.25,-0.9)--++(0.5,0)--cycle;
\node[font=\scriptsize] at (-0.35,-1.5) {$1$};
\coordinate (splitchild42) at (0.35,-0.9);
\draw[draw=black] (splitchild42)--++(-0.25,-0.9)--++(0.5,0)--cycle;
\node[font=\scriptsize] at (0.35,-1.5) {$1$};
\coordinate (splitchild43) at (1.05,-0.9);
\draw[draw=black] (splitchild43)--++(-0.25,-0.9)--++(0.5,0)--cycle;
\node[font=\scriptsize] at (1.05,-1.5) {$1$};
\begin{scope}[on background layer]
\draw[treeedge] (splitroot4)--(splitchild40);
\draw[treeedge] (splitroot4)--(splitchild41);
\draw[treeedge] (splitroot4)--(splitchild42);
\draw[treeedge] (splitroot4)--(splitchild43);
\end{scope}
\node[font=\small] at (0,0.55) {$r=4$};
\node[font=\small] at (0,-2.18) {$1$};
\node[font=\small] at (0,-2.8) {$\deg=0$};
\end{scope}
\end{tikzpicture}
\caption{The five child-defect multisets for $q=4$ and $j=4$. Each triangle represents a depth-$N$ child class, labeled by its normalized defect; dashed triangles denote the unique zero-defect class. Here $A_{a}=A_{N}^{(4)}(a)$ and $r$ is the number of positive-defect children. The first term is subtracted in the finite difference. Only the two $r=2$ terms have degree $j-2=2$; the $r=3,4$ terms have lower degrees. Equal defect labels need not represent identical child classes, hence the multiset factor for $\{2,2,0,0\}$.}
\label{fig:defect-splittings}
\end{figure}

Equation (\ref{eq:pattern-degree}) shows why binary splits determine the leading term: each additional positive-defect child beyond two lowers the degree by one. Figure~\ref{fig:defect-splittings} displays the terms for $q=4$ and $j=4$.

\begin{remark}[Plane fibers and orbit sizes]
\label{rem:plane}
\normalfont
Let $F_{N}(x)$ count plane colorings by defect, so $[x^{j}]F_{N}(x)=|\mathcal{C}_{N,q^{N}-(q-1)j}^{(q)}|$. Keeping the children in order in Lemma~\ref{lem:multiset} gives $F_{N+1}(x)\equiv F_{N}(x)^{q}\pmod{x^{q^{N}}}$. For fixed $j \geq 1$, choose $h$ with $q^{h}>j$. Iterating gives
\begin{equation}
[x^{j}]F_{N}(x)=[x^{j}]F_{h}(x)^{L} = 
\sum_{r=1}^{j}\binom{L}{r}[x^{j}](F_{h}(x)-1)^{r},
\quad L=q^{N-h}, \quad N \geq h.
\end{equation}
Since $F_{1}(x)=1+x$, we have $F_{h}(x)=1+q^{h-1}x+\cdots$. Hence the plane count is a polynomial of degree $j$ in $L$, with leading term $(q^{h-1}L)^{j}/j!=(q^{N-1})^{j}/j!$ from $r=j$.

Each orbit contributes $|G|/|\operatorname{Stab}_{G}(\sigma)|$ colorings to the fiber, where $G=G_{N}^{(q)}$ and $\sigma$ represents the orbit. Under uniform coloring the probability of the fiber is the sum of these sizes divided by $2^{m_{N}^{(q)}}$. For $q=2$, $N=3$ and $j=2$, the three orbits have sizes $2,2,4$, corresponding respectively to one minimum at level one, two sibling minima at level two, and two nonsibling minima at level two.
\end{remark}

\subsection{Exposed minima and ranked skeletons}
\label{sec:skeletons}

Fix $q \geq 2$ and a positive normalized root defect $j$. Call a min-colored vertex \emph{exposed} if it has no min-colored proper ancestor, and write $\mathcal{E}(\sigma)$ for the exposed vertices of a coloring $\sigma$. The height $h(v)$ of a vertex $v$ is the depth of its descendant subtree, so the bottom internal vertices have height one. If $x_{v}$ is the evaluated value of that subtree, set
\begin{equation}
\Delta_{v} \deq \frac{q^{h(v)}-x_{v}}{q-1}.
\end{equation}
Cutting at the exposed minima leaves only plus vertices above the cuts. The normalized root defect therefore satisfies
\begin{equation}
\label{eq:exposed-defect}
j = \sum_{v \in \mathcal{E}(\sigma)}\Delta_{v},
\quad
\Delta_{v} \geq q^{h(v)-1}.
\end{equation}
The inequality follows because a min root at height $h$ has value at most $q^{h-1}$. There are therefore at most $j$ exposed minima, each of height at most $1+\lfloor\log_{q}{j}\rfloor$, so their rooted colored subtrees range over finitely many bottom decorations for fixed $q,j$, independently of $N$.

Keep the paths from the root to the exposed minima and suppress every vertex with a single kept child, including any initial stem. The resulting unordered \emph{skeleton} has $m=|\mathcal{E}(\sigma)|$ leaves, and its branching vertices carry their original levels in $\mathcal{T}_{N}^{(q)}$. If there are $b$ branching vertices, of outdegrees $r_{1},\ldots,r_b$ in the skeleton, then
\begin{equation}
\label{eq:skeleton-branches}
\sum_{i=1}^{b}(r_i-1)=m-1, \quad b \leq m-1 \leq j-1.
\end{equation}
All subtrees omitted above the exposed minima are all-plus. Hence the skeleton, its branch levels, and its exposed-minimum decorations determine the coloring up to child permutations.

\begin{proposition}[Ranked-skeleton leading term]
\label{prop:ranked-skeletons}
Fix $q \geq 2$ and $j \geq 2$. Let $B_{N}^{(q)}(j)$ be the number of classes of defect $j$ with $j$ exposed minima at height one and a binary skeleton whose $j-1$ branching vertices lie on distinct levels. Then, for $N \geq 1$,
\begin{equation}
\label{eq:ranked-skeleton-number}
B_{N}^{(q)}(j) = E_{j-1}\binom{N-1}{j-1}.
\end{equation}
The number of remaining classes of defect $j$ is $O_{q,j}(N^{j-2})$. Consequently,
\begin{equation}
\label{eq:structural-leading-term}
A_{N}^{(q)}(j)=E_{j-1}\binom{N-1}{j-1}+O_{q,j}(N^{j-2}) \quad (N \to \infty).
\end{equation}
For $j=1$, there is a unique defect-one class, so $A_{N}^{(q)}(1)=1$ for $N \geq 1$.
\end{proposition}

\begin{proof}
For the stated family, rank the skeleton's branching vertices in increasing order of their levels. This gives an unordered full binary tree with $j$ leaves and internal ranks increasing along root-to-leaf paths. Deleting its terminal leaves gives an unordered increasing $0$-$1$-$2$ tree on $j-1$ vertices; adding $2-r$ terminal leaves at each vertex of outdegree $r$ reverses this correspondence. Their classical enumeration is $E_{j-1}$: Kuznetsov et al.\ \cite[\S2.3, Theorem~1]{KuznetsovPakPostnikov1994} attribute the result to Foata and Strehl and present Donaghey's bijective proof \cite{Donaghey1975}. Equivalently, Palacios et al.\ give this enumeration for ranked tree shapes, or Tajima trees \cite[\S2.4, Eq.~(3)]{PalaciosEtAl2022}.

For each ranked shape, choose $j-1$ distinct levels from $\{0,\ldots,N-2\}$ and assign them in rank order. Place the exposed minima at level $N-1$, expand the suppressed paths and initial stem, and fill unused child positions with all-plus subtrees. This fits inside every $q$-ary tree, with child-position choices equivalent under $G_{N}^{(q)}$. The ranked shape and level set are recoverable from the resulting class, proving (\ref{eq:ranked-skeleton-number}).

For fixed $q,j$, (\ref{eq:exposed-defect}) leaves finitely many skeleton shapes and bottom decorations. A skeleton with $b$ branching vertices admits $O(N^b)$ level assignments; once the branch levels are chosen, the decorations fix the leaf levels and hence all suppressed path lengths. Thus $b \leq j-2$ gives the required remainder bound. Otherwise, (\ref{eq:skeleton-branches}) forces $m=j$ and a binary skeleton, while (\ref{eq:exposed-defect}) forces every exposed minimum to have height one. A class outside the stated family must then have coincident branch levels, leaving at most $j-2$ distinct levels and again $O(N^{j-2})$ assignments. Summing over the finitely many shapes and decorations proves (\ref{eq:structural-leading-term}).

When $j=1$, (\ref{eq:exposed-defect}) forces a single height-one minimum, whose position is unique up to child permutations.
\end{proof}

Since $\binom{N-1}{j-1}\sim N^{j-1}/(j-1)!$, (\ref{eq:structural-leading-term}) gives a second proof of the leading coefficient in Theorem~\ref{thm:arity}. Once polynomiality is known, this argument requires no further use of the multiset recurrence.

If $R_{j}$ denotes the number of ranked binary shapes with $j$ leaves, the root-split recursion for $R_{j}$ \cite[Eq.~(3)]{PalaciosEtAl2022} becomes (\ref{eq:leading-recurrence}) under $\lambda_{j}=R_{j}/(j-1)!$: at leading order, both proofs split at the root in the same way.

\begin{figure}[tbp]
\centering
\begin{tikzpicture}[x=1cm,y=1cm]
\node[font=\small] at (-5.6,0.6) {Level};
\node[font=\small, anchor=east] at (-5.3,0) {$\ell_1$};
\node[font=\small, anchor=east] at (-5.3,-0.9) {$\ell_2$};
\node[font=\small, anchor=east] at (-5.3,-1.8) {$\ell_3$};
\node[font=\small, anchor=east] at (-5.05,-2.8) {$N-1$};
\begin{scope}[shift={(-3,0)}]
\node[font=\small] at (0,0.6) {(a) Comb};
\node[plusnode] (comb1) at (-0.9,0) {$+$};
\node[plusnode] (comb2) at (-0.1,-0.9) {$+$};
\node[plusnode] (comb3) at (0.8,-1.8) {$+$};
\node[font=\scriptsize, anchor=west] at (-0.59,0.08) {$1$};
\node[font=\scriptsize, anchor=west] at (0.21,-0.82) {$2$};
\node[font=\scriptsize, anchor=west] at (1.11,-1.72) {$3$};
\node[minnode] (combmin1) at (-1.65,-2.8) {$1$};
\node[minnode] (combmin2) at (-0.55,-2.8) {$1$};
\node[minnode] (combmin3) at (0.45,-2.8) {$1$};
\node[minnode] (combmin4) at (1.55,-2.8) {$1$};
\begin{scope}[on background layer]
\draw[treeedge] (comb1)--(comb2)--(comb3);
\draw[treeedge] (comb1)--(combmin1.north);
\draw[treeedge] (comb2)--(combmin2.north);
\draw[treeedge] (comb3)--(combmin3.north);
\draw[treeedge] (comb3)--(combmin4.north);
\end{scope}
\end{scope}
\begin{scope}[shift={(3,0)}]
\node[font=\small] at (0,0.6) {(b) Balanced};
\node[plusnode] (balanced1) at (0,0) {$+$};
\node[plusnode] (balanced2) at (-1,-0.9) {$+$};
\node[plusnode] (balanced3) at (1,-1.8) {$+$};
\node[font=\scriptsize, anchor=west] at (0.31,0.08) {$1$};
\node[font=\scriptsize, anchor=west] at (-0.69,-0.82) {$2$};
\node[font=\scriptsize, anchor=west] at (1.31,-1.72) {$3$};
\node[minnode] (balancedmin1) at (-1.5,-2.8) {$1$};
\node[minnode] (balancedmin2) at (-0.5,-2.8) {$1$};
\node[minnode] (balancedmin3) at (0.5,-2.8) {$1$};
\node[minnode] (balancedmin4) at (1.5,-2.8) {$1$};
\begin{scope}[on background layer]
\draw[treeedge] (balanced1)--(balanced2);
\draw[treeedge] (balanced1)--(balanced3);
\draw[treeedge] (balanced2)--(balancedmin1.north);
\draw[treeedge] (balanced2)--(balancedmin2.north);
\draw[treeedge] (balanced3)--(balancedmin3.north);
\draw[treeedge] (balanced3)--(balancedmin4.north);
\end{scope}
\end{scope}
\end{tikzpicture}
\caption{The $E_3=2$ ranked binary skeletons with four leaves. Squares are exposed height-one minima, each of value $1$; numbers beside plus vertices give their ranks. Choose any $0 \leq \ell_1<\ell_2<\ell_3 \leq N-2$ and assign the branch levels in rank order, giving $B_N^{(q)}(4)=2\binom{N-1}{3}$ for every $q \geq 2$. Edges represent paths of plus vertices; the initial stem, unused all-plus subtrees, and unit leaves below the minima are omitted.}
\label{fig:ranked-skeletons}
\end{figure}
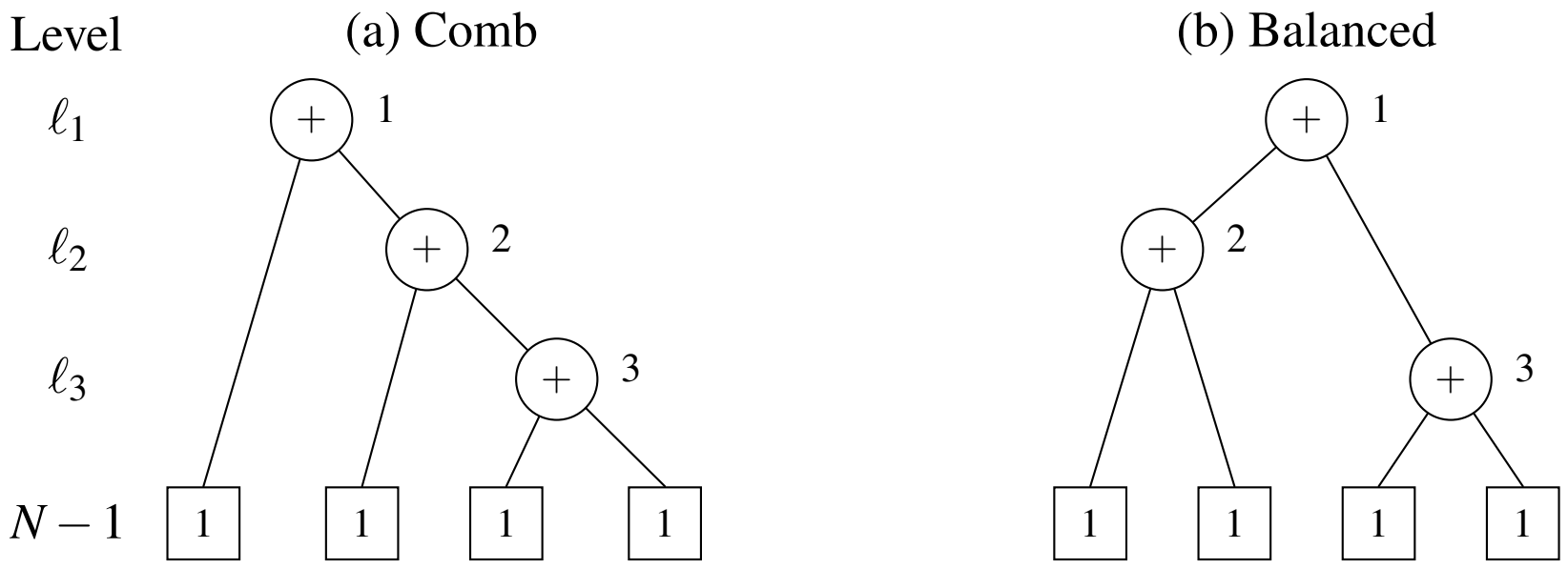

Ranked binary skeletons give the arity-independent $N^{j-1}$ term; higher-order branchings, bottom decorations, and coincident branch levels contribute only at lower order. Figure~\ref{fig:ranked-skeletons} illustrates the leading family for $j=4$.

\subsection{A classical array and the first min-plus correction}
\label{sec:classical-array}

For $j \geq 1$ and $k \geq 0$, let $C_{j}(k)$ be the number of unlabeled rooted trees with exactly $j$ leaves, all at level $k$, with the root at level zero and unary vertices allowed. Huberman and Hogg give their multiset recurrence and small tables \cite[Eqs.~(5)--(7), Table~I]{HubermanHogg1986}; $C_j(k)$ is entry $(j,k)$ of OEIS sequence \href{https://oeis.org/A290353}{A290353} \cite{OEIS}. The generating functions in the leaf number $j$ at successive levels $k$ are related by the Euler transform. Equivalently, $C_{j}(k)$ is the number of orbits of $j$-subsets of the leaves of a rooted tree of height $k$ in which every nonterminal vertex has countably infinitely many children, under the $k$-fold iterated wreath product of symmetric groups on countably infinite sets \cite[\S4.2]{Cameron2000}.

For $q>j$, (\ref{eq:exposed-defect}) excludes exposed minima above height one, and hence any higher minimum: it would itself be exposed or have an exposed minimum ancestor. Thus a coloring is specified by a $j$-subset of the height-one vertices. The paths to this subset, with unary vertices retained, form a tree with $j$ leaves at level $N-1$. Conversely, every rooted tree with $j$ leaves, all at level $N-1$, embeds in $\mathcal{T}_{N}^{(q)}$, since its outdegrees are at most $j<q$. Coloring its terminal vertices min and filling unused child positions with all-plus subtrees reverses the construction up to child permutations, proving
\begin{equation}
\label{eq:classical-array}
A_{N}^{(q)}(j) = C_{j}(N-1), \quad q > j, \quad N \geq 1.
\end{equation}
The constraint $\sum_{a} m_{a} \leq q$ is automatic. Lemma~\ref{lem:multiset} applies from $N=1$, since $q^{N} \geq q > j$, and the depth-one defect generating function is $1+x$. Thus (\ref{eq:multiset-recurrence}) reduces to the Euler-transform recursion defining the columns of \href{https://oeis.org/A290353}{A290353}. In the OEIS orientation, fixed $j$ gives a row of the array \href{https://oeis.org/A290353}{A290353}, and the columns $N-1=2,3,4$ are the partition numbers and the sequences \href{https://oeis.org/A001970}{A001970} and \href{https://oeis.org/A007713}{A007713}.

The OEIS tabulates closed forms for $1 \leq j \leq 10$ as sequences \href{https://oeis.org/A000012}{A000012}, \href{https://oeis.org/A000027}{A000027}, \href{https://oeis.org/A000217}{A000217}, \href{https://oeis.org/A000330}{A000330}, \href{https://oeis.org/A007715}{A007715}, and \href{https://oeis.org/A290360}{A290360}--\href{https://oeis.org/A290364}{A290364}, all with leading coefficient $E_{j-1}/(j-1)!$ \cite{OEIS}. For example, sequence \href{https://oeis.org/A007715}{A007715} gives
\begin{equation}
C_5(k) = \frac{k(k+1)(5k^{2}+k+6)}{24},
\end{equation}
so (\ref{eq:classical-array}) yields $P_{5}^{(q)}(N) = N(N-1)(5N^{2}-9N+10)/24$ for $q>5$. For $q>j$, Theorem~\ref{thm:arity} gives the polynomial degree and Euler leading coefficient for every $j$.


\begin{corollary}[First min-plus correction]
\label{cor:first-minplus-correction}
For $q \geq 2$ and $N \geq 2$,
\begin{equation}
\label{eq:first-minplus-correction}
A_{N}^{(q)}(q)=C_{q}(N-1)+1.
\end{equation}
\end{corollary}

\begin{proof}
Child-permutation classes of bottom-only colorings of defect $q$ correspond to unlabeled rooted trees with $q$ leaves, all at level $N-1$, since a tree with $q$ leaves has outdegree at most $q$.
At $j=q$, (\ref{eq:exposed-defect}) forces any exposed minimum above height one to be the sole exposed minimum, at height two and with normalized defect $q$. Its value is $q$, forcing its height-one children to be plus-colored; all other internal vertices are also plus-colored. Its position at level $N-2$ is unique up to child permutations, giving the extra orbit.
\end{proof}

For $q \leq j$, child-permutation classes of bottom-only colorings are still subset orbits under an iterated wreath product of symmetric groups, with the underlying tree now constrained to outdegree at most $q$. Min-plus evaluation adds upper-level minima with bounded decorations that interact with the branching restriction. By Proposition~\ref{prop:ranked-skeletons}, these additional classes leave the Euler leading coefficient unchanged.


\section{Low-defect polynomials and arity-dependent terms}
\label{sec:examples}

The arity determines how many of the highest coefficients agree with the classical row polynomial. By Theorem~\ref{thm:arity} and (\ref{eq:classical-array}), there is a polynomial $Q_j$ such that $Q_j(N)=C_j(N-1)$ for every $N \geq 1$.

\begin{proposition}[Stabilization of the highest coefficients]
\label{prop:top-coefficients}
Let $q \geq 2$ and $j \geq 1$. Recall from (\ref{eq:classical-array}) that $P_j^{(q)}=Q_j$ when $q>j$. For $2 \leq q \leq j$,
\begin{equation}
\label{eq:arity-correction-degree}
\deg\bigl(P_j^{(q)}-Q_j\bigr) \leq j-q.
\end{equation}
Thus the highest $\min(q-1,j)$ coefficients agree with those of $Q_j$. Equivalently, for $0 \leq i \leq j-1$, the coefficient of $N^{j-1-i}$ in $P_j^{(q)}$ equals that of $Q_j$ whenever $q \geq i+2$.
\end{proposition}

\begin{proof}
Fix $q$ and write $D_a=P_a^{(q)}-Q_a$. Corollary~\ref{cor:first-minplus-correction} gives $D_q=1$. For $j>q$, assume the degree bound for smaller defects.

For sufficiently large $N$, subtract from (\ref{eq:multiset-recurrence}) the recurrence for $Q_j$, obtained by replacing $A_N^{(q)}(a)$ with $Q_a(N)$ and omitting the bound $r=\sum_a m_a \leq q$. Remove the single-child term $m_j=1$ from each recurrence. Patterns with $r>q$ have degree at most $j-r \leq j-q-1$, by (\ref{eq:pattern-degree}).

For a pattern present in both recurrences, every child defect is smaller than $j$ and $r \geq 2$. A factor can differ only at a defect $a \geq q$. Since $\deg D_a \leq a-q$, the polynomial difference
\begin{equation}
\binom{P_a^{(q)}+m_a-1}{m_a} - \binom{Q_a+m_a-1}{m_a}
\end{equation}
has degree at most $(m_a-1)(a-1)+(a-q)=m_a(a-1)-(q-1)$: it is divisible by $D_a$, and the remaining factor has degree at most $(m_a-1)(a-1)$. Replace the factors one at a time in the product. Each nonzero difference between successive products therefore has degree at most
\begin{equation}
\sum_a m_a(a-1)-(q-1)=j-r-(q-1) \leq j-q-1.
\end{equation}
Hence $D_j(N+1)-D_j(N)$ has degree at most $j-q-1$, so $\deg D_j \leq j-q$. The constant of summation lies within the bound, since $j>q$.
\end{proof}

The degree bound need not be attained: $P_4^{(3)}-Q_4=2$ is constant, although (\ref{eq:arity-correction-degree}) permits a linear term. The first four polynomials are listed in Table~\ref{tab:polynomials}, with equality $A_{N}^{(q)}(j)=P_{j}^{(q)}(N)$ for $q^{N}>j$ by Theorem~\ref{thm:arity}. Here the $q \geq 5$ column is $C_{j}(N-1)$, and (\ref{eq:first-minplus-correction}) accounts for the extra unit in each diagonal entry $q=j$.

\begin{table}[htbp]
\centering
\caption{The first fixed-defect orbit polynomials, with $S_{N} \deq \frac{1}{6}N(N-1)(2N-1) = \sum\limits_{k=1}^{N-1}k^{2}$. The columns differ in the lower coefficients only.}
\label{tab:polynomials}
\begin{tabular}{ccccc}
\toprule
$j$ & $q=2$ & $q=3$ & $q=4$ & $q \geq 5$ \\
\midrule
$1$ & $1$ & $1$ & $1$ & $1$ \\[3pt]
$2$ & $N$ & $N-1$ & $N-1$ & $N-1$ \\[3pt]
$3$ & $1+\binom{N}{2}$ & $1+\binom{N}{2}$ &
$\binom{N}{2}$ & $\binom{N}{2}$ \\[3pt]
$4$ & $S_{N}+N-2$ & $S_{N}+2$ & $S_{N}+1$ & $S_{N}$ \\[3pt]
\bottomrule
\end{tabular}
\end{table}

These formulas follow from the first few rows and the multiset recurrence. At depth one, the two child classes have values $1$ and $q$, and normalized defects $1$ and $0$. At depth two, a sum root has defect equal to the number of min-colored children, with exactly one orbit for each such number. A min root with all children sum-colored has defect $q$ and contributes one orbit; a min root with at least one min-colored child has defect $q+1$ and contributes $q$ orbits. Consequently,
\begin{equation}
\label{eq:depth-two-seeds}
A_{2}^{(q)}(j) =
\begin{cases}
1, & 0 \leq j<q, \\
2, & j=q, \\
q, & j=q+1, \\
0, & \text{otherwise}.
\end{cases}
\end{equation}

For $j=3$, the two-child split has defects $1,2$ and the additional three-child split has defects $1,1,1$. Thus, for $N \geq 2$,
\begin{equation}
\label{eq:defect-three-difference}
A_{N+1}^{(q)}(3)-A_{N}^{(q)}(3) = A_{N}^{(q)}(2) + \ind_{\{q \geq 3\}} = N.
\end{equation}
The depth-two seeds are $2$ for $q=2,3$ and $1$ for $q \geq 4$, giving the third row of the table.

For $j=4$, the two-child splits have defects $1,3$ and $2,2$, the three-child split has defects $1,1,2$, and the four-child split has defects $1,1,1,1$. Since $A_{N}^{(q)}(1)=1$, the recurrence becomes
\begin{equation}
\label{eq:defect-four-difference}
A_{N+1}^{(q)}(4)-A_{N}^{(q)}(4) = A_{N}^{(q)}(3) + \binom{A_{N}^{(q)}(2)+1}{2} +\ind_{\{q \geq 3\}}{\mku}A_{N}^{(q)}(2) + \ind_{\{q \geq 4\}}.
\end{equation}
For $q=2$ this is $N^{2}+1$ in its valid range $N \geq 3$, while for $q \geq 3$ it is $N^{2}$ for $N \geq 2$. For $q \geq 3$, the fourth-row polynomials in Table~\ref{tab:polynomials} follow by summing the finite differences from the initial values in (\ref{eq:depth-two-seeds}). In the binary case, there are $2,2,1,1$ depth-two orbits at values $1,2,3,4$, respectively. At depth three, a plus root of value four contributes $2\cdot1+\binom{2+1}{2}=5$ classes, from child values $\{1,3\}$ and $\{2,2\}$; a min root contributes one class, from $\{4,4\}$. Hence $A_{3}^{(2)}(4)=6$. Summing the finite differences gives the fourth row.

Splits with three or four positive-defect children and arity-dependent seeds both affect the lower coefficients.


\section{Concluding remarks}
\label{sec:concluding}

The recurrence and the exposed-minimum decomposition give complementary explanations of the Euler leading coefficient. Comparing leading terms in the recurrence yields the differential equation for $\sec z+\tan z$, while the decomposition identifies the dominant classes as ranked binary skeletons with freely chosen branch levels. The ranked shapes supply the Euler numbers, and their level choices supply the polynomial growth. These skeletons fit inside every $q$-ary tree, explaining why the leading coefficient is independent of arity.

For $q>j$, the enumeration coincides with the classical array $C_{j}(N-1)$, whose tabulated rows already exhibit Euler leading coefficients. For $q \leq j$, the branching bound and upper-level minima affect only coefficients of degree $j-q$ and below, by Proposition~\ref{prop:top-coefficients}. The first min-plus correction occurs at $q=j$, where one additional class appears from depth two onwards.

A finer enumeration of skeletons and their bottom decorations could identify the first coefficient that changes with arity and describe the remaining coefficients combinatorially. It would need to include coincident branch levels and higher-order branching, and to explain how these contributions relate to the arity-dependent initial rows of the recurrence. For a fixed decorated skeleton, the admissible level assignments suggest an order-polynomial formulation (see Stanley \cite[\S\S3.12 and 3.15]{Stanley2012}).

How far can the defect grow with the depth before the Euler asymptotic of Theorem~\ref{thm:arity} ceases to hold? In particular, does it remain valid whenever $j\log j=o(N)$? A related question concerns the diagonal $j=n$, $N=n+1$. For the unrestricted enumeration $C_n(n)$, Kote\v{s}ovec has conjectured an asymptotic formula in OEIS \href{https://oeis.org/A290354}{A290354} \cite{OEIS}. For fixed $q\geq 2$, is there a constant $c_q>0$ such that
\begin{equation}
A_{n+1}^{(q)}(n) \sim c_q(2/\pi)^n n^{n-\beta_q},
\end{equation}
with $\beta_2=2$ and $\beta_q=4/3$ for $q\geq 3$?




\section*{Declaration on the use of generative AI}

During the preparation of this manuscript the author used Anthropic's Claude Opus~5.5 AI model to check the displayed identities and tables, to run adversarial reviews of successive drafts, one of which drew attention to the coefficient-stabilization pattern of Proposition~\ref{prop:top-coefficients}, and to suggest improvements in wording. The author wrote the manuscript, assessed all suggestions, and takes full responsibility for the content of the publication.

\section*{Acknowledgment}

I would like to thank an anonymous referee and Professor Toufik Mansour (U.~Haifa), editor of \emph{Enumerative Combinatorics and Applications}, for  useful comments and suggestions that improved the manuscript. This work was partially supported by Funda\c{c}\~{a}o de Amparo \`{a} Pesquisa do Estado de S\~{a}o Paulo (FAPESP), Brazil, under grant no.~2020/04475-7.


\medskip

\centerline{$\star$ --- $\star$ --- $\star$}

\end{document}